\documentclass[11pt,a4paper]{article}
\usepackage[T1]{fontenc}
\usepackage{lmodern}
\usepackage{amsmath,amssymb,amsthm}
\usepackage{enumitem}
\usepackage{microtype}
\usepackage{mdframed}
\usepackage{xcolor}
\usepackage[margin=0.95in]{geometry}
\usepackage{xurl}
\usepackage[hidelinks]{hyperref}
\allowdisplaybreaks[2]
\newtheorem{theorem}{Theorem}
\newtheorem{proposition}{Proposition}
\newtheorem{lemma}{Lemma}

\DeclareMathOperator{\Off}{Off}
\newcommand{\E}{\mathbb E}
\newcommand{\Pp}{\mathbb P}

\AddToHook{env/thebibliography/begin}{%
    \small
    \raggedright
    \setlength{\emergencystretch}{3em}%
    \setlength{\itemsep}{1pt}%
    \setlength{\parsep}{0pt}%
}

\newcommand{\ind}[1]{\mathbf{1}_{\{#1\}}}
\title{Exploration-based proof of the  Kozma--Nitzan inequality}
\author{Joost Jorritsma\footnote{University of Oxford, Department of Statistics. Email: joost.jorritsma@stats.ox.ac.uk}}
\date{}
\begin{document}
\newgeometry{top=1cm,bottom=0.9in,
             left=0.95in,right=0.95in}
\maketitle
\vspace{-1.7em}
\begin{abstract}
We give a proof of the pre-FKG Kozma--Nitzan inequality, which implies $\theta(p_c)=0$ for bond percolation on $\mathbb{Z}^d$, $d\geq 3$. We rely on an exploration process that reveals a cluster at each step, tracking discovered vertex weights. The proof avoids the matrix, covariance, and cone formalisms from previous expositions, and  also works for the random-cluster model with $q\!\ge\!1$.
\end{abstract}
\vspace{-1.4em}
\section{Introduction}
\vspace{-0.5em}
Let $G=(V,E)$ be a finite graph on which we consider bond percolation. Each edge $e$ is open independently with probability $p_e\in(0,1)$. Write $x\leftrightarrow y$ when $x$ and $y$ are connected by an open path. The post-FKG Kozma--Nitzan inequality~\cite{KozmaNitzan} asserts that, for $A\subseteq V$ and $s,t\in V$,
\begin{equation}\label{eq:conjecture}
\Pp(s\leftrightarrow A,\ s\leftrightarrow t)
\geq \Pp(s\leftrightarrow A)\ \min_{a\in A}\Pp(a\leftrightarrow t).\vspace{-2pt}
\end{equation}
Kozma and Nitzan~\cite{KozmaNitzan} showed that their conjectured inequality implies $\theta(p_c)=0$ for Bernoulli bond percolation on $\mathbb Z^d$, $d\geq3$. The conjecture has since been proved by AI systems~\cite{BouRabee,Leder,openai}.

For $A=\{a\}$, the inequality follows immediately from FKG. For larger sets $A$, one would like to explore a connection from $s$ to $A$ and then continue towards $t$ from the vertex reached. However, the exploration towards $A$ may have revealed closed edges that would otherwise help us connect to $t$, so we cannot simply lower bound the probability of continuing to $t$ by $\min_{a\in A}\Pp(a\leftrightarrow t)$. 

We prove a stronger inequality than \eqref{eq:conjecture} that compares the cluster statistics at $s$ and at a suitable vertex of $A$. It was first proved by AI in \cite{BouRabee}.
We write $C_s$ for the open cluster of~$s$ and call a function $F$ of clusters \emph{increasing} if $C\subseteq C'$ implies $F(C)\leq F(C')$. As usual, $\E[Y;B]=\E[Y\mathbf1_B]$ denotes an expectation restricted to an event $B$.
\begin{theorem}[Pre-FKG Kozma--Nitzan inequality]\label{thm:strong}
Let $A\subseteq V$, $s\in V$, and let $F$ be an increasing function of clusters. If $a\in A$ minimizes $\E[F(C_v)]$ over $v\in A$, then
\begin{equation}\label{eq:strong}
\E[F(C_s);s\leftrightarrow A]
\geq \E[F(C_a);s\leftrightarrow A].
\end{equation}
\end{theorem}
The same connection event occurs on both sides; only the considered cluster changes provided $a\not\leftrightarrow s$.  Choosing $a\in A$ to minimize $\Pp(a\leftrightarrow t)$, Theorem~\ref{thm:strong} and applying FKG give
\[
\Pp(s\leftrightarrow t,\ s\leftrightarrow A)
\geq \Pp(a\leftrightarrow t,\ s\leftrightarrow A)
\geq \Pp(a\leftrightarrow t)\ \Pp(s\leftrightarrow A)
=\min_{a'\in A}\Pp(a'\leftrightarrow t)\ \Pp(s\leftrightarrow A).
\]

\noindent\textbf{Background and contribution. } This note grew out of a reading group at Oxford during Michaelmas term 2026, studying the expositions by Blanc-Renaudie~\cite{BlancRenaudie} and Gou\'er\'e~\cite{Gouere}. 
We develop the proof step by step through cluster exploration, naturally leading to the weights appearing in~\cite{Gouere} (characterized further in Section \ref{sec:characterization}) and to the key ingredients of the earlier proofs.

\smallskip
 We decompose the fluctuation of $\ind{s\leftrightarrow A}$ into contributions from successively explored clusters. Requiring these contributions to have mean zero determines the weights uniquely, and we show that this centering condition is necessary and sufficient for a clusterwise correlation inequality. We avoid the matrix, covariance and cone formalisms of earlier proofs, but are still led to the same lemmas as in \cite{BlancRenaudie, Gouere}. These lemmas use the Off method, among others to analyse the transition operator of a Markov chain introduced by van den Berg, H\"aggstr\"om and Kahn~\cite{BHK}. 
Theorem~\ref{thm:strong}, previously shown in~\cite{BlancRenaudie} using an operator-theoretic approach (not contained in~\cite{Gouere}),  follows naturally from the clusterwise correlation inequality. As in~\cite{BlancRenaudie}, our approach extends verbatim to hypergraphs, yielding $\theta(p_c)=0$ for site percolation on $\mathbb{Z}^d$, $d\ge 3$; see~\cite{BouRabeeLeder, BouRabee}. 

\smallskip
\emph{Random-cluster model.\ } Jiang, Lang and Sun~\cite{JiangLangSun} established the pre-FKG inequality for the random-cluster model with $q\geq1$. Using their deletion monotonicity lemma, we show in Section~\ref{sec:FK} that our exploration argument extends to this setting as well.

\restoregeometry

\section{Cluster exploration and a weighted correlation inequality}
\noindent\textbf{Notation.\ }
Throughout the proof, let
$(a_1,\ldots,a_n)$ be an ordering of the vertices in $A$ and abbreviate
$A_{<r}=\{a_1,\ldots,a_{r-1}\}$, $C_r=C_{a_r}$,
and $C_{<r}=C_1\cup\cdots\cup C_{r-1}$.
Whenever we condition on a cluster or a union of clusters, we condition on
both its vertex set and the states of all edges
incident to its vertices.
For a vertex set $C\subseteq V$, write $\Pp_{\Off C}$
for the law of independent percolation with all edges
incident to $C$  closed, and $\E_{\Off C}$ for
its expectation.
We write $[n]=\{1,\ldots,n\}$.

\medskip\noindent\textbf{Post-FKG.\ }
We begin with the weaker post-FKG inequality, which will guide us towards a proof of Theorem~\ref{thm:strong}. It asserts that for every increasing cluster function $F$, 
\begin{equation}\label{eq:post}
\mathbb E[F(C_s);s\leftrightarrow A]
\geq
\mathbb P(s\leftrightarrow A)
\min_{a\in A}\mathbb E[F(C_a)].
\end{equation}
To prove \eqref{eq:post}, we seek weights $\gamma=(\gamma_a: a\in A)$ that distribute the probability of connecting to $A$ among its vertices such that for \emph{every increasing function} $F$ on clusters,\footnote{The existence of weights independent of $F$ is actually equivalent to \eqref{eq:post} by the minimax theorem, as
\[
\begin{aligned}
\max_\gamma\min_F \Big( \mathbb E[F(C_s);s\leftrightarrow A]
-
\sum_{a\in A}\gamma_a\mathbb E[F(C_a)] \Big)&=\min_F\Big( \mathbb E[F(C_s);s\leftrightarrow A]
-
\min_\gamma\sum_{a\in A}\gamma_a\mathbb E[F(C_a)]\Big)\\
&=\min_F \big(\mathbb E[F(C_s);s\leftrightarrow A]
-
\Pp(s\leftrightarrow A)\min_{a\in A} \mathbb E[F(C_a)]\big).
\end{aligned}
\]
Here the extrema range over nonnegative weights summing to $\Pp(s\leftrightarrow A)$ and increasing functions taking values in $[0,1]$, respectively. Restricting to such functions is without loss of generality by shifting and rescaling.
}
\begin{equation}\label{eq:gamma-conditions1}
 \mathbb E[F(C_s);s\leftrightarrow A]
\ge
\sum_{a\in A}\gamma_a\mathbb E[F(C_a)], \qquad\sum_{a\in A}\gamma_a=\Pp(s\leftrightarrow A), \qquad \gamma\ge 0.
\end{equation}
Indeed, for any  $\gamma$ satisfying \eqref{eq:gamma-conditions1}, the right-hand side in the first constraint is then at least $\mathbb P(s\leftrightarrow A)\min_{a\in A}\mathbb E[F(C_a)]$. Moreover, applying the first constraint to the constant (increasing) functions $F\equiv \pm 1$  shows that the second constraint is implied by the first constraint.  The set of weights satisfying~\eqref{eq:gamma-conditions1} is compact and convex. 

Rather than attempting to characterize this entire set now, we construct a particular element $\gamma^\ast=(\gamma_1^\ast,\ldots,\gamma^\ast_n)$ for each ordering  $(a_1,\ldots,a_n)$ of $A$. The resulting weights depend on the chosen ordering. In Section~\ref{sec:characterization},
we show that these weight vectors correspond to the extreme
points of the set of all weights satisfying \eqref{eq:gamma-conditions1}.

\medskip\noindent\textbf{Collecting weights assigned to
vertices in $A$.\ } 
Suppose we have equipped our ordered vertices $(a_1,\ldots,a_n)$ with weights $(\gamma_1,\ldots,\gamma_n)$. Imagine revealing their entire clusters in order, skipping vertices whose clusters have already been discovered. Whenever we explore a new cluster $C$ from a vertex $a_r$, we record $w(C)=\ind{s\in C}-\sum_j\gamma_j\ind{a_j\in C}$, which tracks whether we have discovered $s$, minus the total weight discovered in this cluster. We set $W_r^\gamma=w(C)$ and call $a_r$ the first
representative of $C$. For every skipped vertex $a_j$, we set $W_j^\gamma=0$.

The first representative of a cluster is simply the earliest vertex of $A$ it contains. Once the ordering of $A$ is fixed, the assignment does not depend on the order in which we actually reveal the clusters: each $W_r^\gamma$ is determined by $C_r$.
This yields a process $W^\gamma=(W_1^\gamma, \ldots, W_n^\gamma)$ such that 
\begin{equation}\label{eq:wr}
W_r^\gamma
=
\ind{a_r\not\leftrightarrow A_{<r}}\bigg(\mathbf 1_{\{s\leftrightarrow a_r\}}
-
\sum_{j=r}^n\gamma_j
\mathbf 1_{\{a_j\leftrightarrow a_r\}}\bigg).
\end{equation}
After we have explored all clusters containing a vertex in $A$, each vertex of $A$ is discovered exactly once, while $s$ is discovered if and only if it connects to $A$. Therefore, we have for any $\gamma\in\mathbb{R}^n$,
\begin{equation}\label{eq:total-fluctuation}
\sum_{r=1}^n W_r^\gamma
=
\mathbf 1_{\{s\leftrightarrow A\}}
-
\sum_{j=1}^n\gamma_j.\tag{Total Fluctuation}
\end{equation}
\textbf{Takeaway:\ }\emph{$W^\gamma$ splits the fluctuation of $\mathbf{1}_{\{s\leftrightarrow A\}}$ into contributions from successive clusters once\\ \phantom{Takeaway: }     we impose $\sum_j \gamma_j=\Pp(s\leftrightarrow A)$, or equivalently, $\E[\sum_r W_r^\gamma]=0$, \\\phantom{Takeaway: .}implied if $\sum_r\E[F(C_r)\ W_r^\gamma]\ge 0$ for the increasing functions $F\equiv\pm1$.} 

\pagebreak[3]
\smallskip
Suppose that at each exploration step $r$ we multiply the recorded contribution $W_r^\gamma$ by the cluster statistic $F(C_r)$. Each vertex $a_j$ then contributes $-\gamma_j F(C_r)=-\gamma_j F(C_j)$ when discovered in $C_r$, while discovering $s$ contributes $F(C_s)$. Summing over all exploration
steps  gives
\begin{equation}
\sum_{r=1}^n F(C_r)\ W_r^\gamma
= F(C_{s})\ind{s \leftrightarrow A} - \sum_{j=1}^n \gamma_jF(C_j). \label{eq:sum-identity}
\end{equation}
Taking expectations, the conditions in \eqref{eq:gamma-conditions1} that we want $\gamma$ to satisfy (for our fixed ordering) are equivalent to
\begin{equation}\label{eq:gamma-conditions} 
\sum_{r=1}^n \E[F(C_r)\ W_r^\gamma]\ge 0,\qquad \gamma\ge 0.
\end{equation}
\noindent
\textbf{How do we choose the weights?\ }
Rather than establishing the first constraint
in \eqref{eq:gamma-conditions} only after summing
over all exploration steps, we aim to establish it
term by term. Since $W_r^\gamma$ depends only on
$\gamma_r,\ldots,\gamma_n$, it is natural to try
to choose the weights backwards, securing one
contribution at a time.
Our main proposition shows that this
is indeed possible.

\begin{proposition}\label{prop:weighted}
For any fixed ordering of $A$, there exists a unique
vector $\gamma^\ast\in\mathbb R^n$ such that for every increasing cluster function $F$ and every
$r\in[n]$,
\[
    \E[F(C_r)\ W_r^{\gamma^\ast}]\ge 0.
\]
\end{proposition}

Considering the constant functions $F\equiv\pm1$,
we see that $\gamma^\ast$ necessarily satisfies
$\E[W_r^{\gamma^\ast}]=0$ for every $r\in[n]$.
By \eqref{eq:wr}, this is a linear system
with a unique solution, see \eqref{eq:gamma-formula} below.\footnote{The solution $\gamma_r^\ast$  coincides with the row corresponding to the vertex $s$ in the matrix $\Gamma$ from \cite{Gouere}.  Applying Proposition~\ref{prop:weighted}
with $s=a_i$ and $A=A_{<i}$ for each $i$
recovers the full matrix inequality of \cite[Proposition 3]{Gouere}.
Consequently, it also implies \cite[Theorem~3]{BlancRenaudie}.} The difficulty lies in
showing that these weights indeed satisfy the
desired inequalities, which we do in Section~3.
The following lemma shows that the inequalities
in Proposition~\ref{prop:weighted} also imply
nonnegativity of the weights. Thus, all conditions in \eqref{eq:gamma-conditions1} are satisfied for $\gamma=\gamma^\ast$, implying the post-FKG inequality \eqref{eq:post}.

\begin{lemma}\label{cor:nonneg}
Let $\gamma\in\mathbb R^n$ and fix $r\in[n]$. If $\E[F(C_r)\ W_r^\gamma] \ge 0$ for every increasing cluster function $F$, we must have that $\gamma_r\ge 0$.
\end{lemma}
\begin{proof}
The assumed inequality reverses for any \emph{decreasing} cluster function $F$. Using the definition of $W_r^\gamma$ in \eqref{eq:wr}, we have
\[
\sum_{j=r}^{n}\gamma_j\,\E[F(C_j);a_j\leftrightarrow a_r, a_r\not\leftrightarrow A_{<r}] \ge \E[F(C_r); s\leftrightarrow a_r, a_r\not\leftrightarrow A_{<r}].
\]
To isolate $\gamma_r$, we choose the  indicator $F_r(C) = \mathbf{1}_{\{C\cap A\setminus\{a_r\}=\emptyset\}}$
that forbids connecting to any other vertex in $A$ but $a_r$. As $a_j\leftrightarrow a_j$, $F_r(C_j)$ trivially vanishes for $j\neq r$, yielding
\[
\gamma_r\,\Pp(a_r\not\leftrightarrow A\setminus\{a_r\})  \ge \Pp(s\leftrightarrow a_r, a_r\not\leftrightarrow A\setminus\{a_r\}).
\]
Since with positive probability all edges incident to $a_r$ are closed, the probability on the left-hand side is strictly positive. It follows that $\gamma_r\ge 0$.
\end{proof}

\noindent\textbf{Pre-FKG.\ }
We next show that the stronger pre-FKG inequality in Theorem~\ref{thm:strong} also follows.
\begin{proof}[Proof of Theorem~\ref{thm:strong} subject to Proposition \ref{prop:weighted}]
Set $a_1=a$ as the vertex minimizing $\E[F(C_v)]$ over $v\in A$; fix an arbitrary order for the other vertices. We let $\gamma=\gamma^\ast$ and write $W_r=W_r^\gamma$. As $\gamma_r\ge 0$ for all $r$, it suffices to prove the stronger inequality
\begin{equation}\label{eq:fkg-stronger-proof}
\E[F(C_s)-F(C_a);s\leftrightarrow A] - \sum_{j=1}^n\gamma_j
\E[F(C_j) -F(C_{a})]
\, \geq\,  0.
\end{equation}
Using \eqref{eq:sum-identity} and  \eqref{eq:total-fluctuation}, we obtain
\[
\begin{aligned}
\E[F(C_s)-F(C_a)&;s\leftrightarrow A]
-\sum_{j=1}^n\gamma_j\E[F(C_j)-F(C_a)]
\\
&\quad=
\E[F(C_s);s\leftrightarrow A]
-\sum_{j=1}^n\gamma_j\E[F(C_j)]
-
\E\big[F(C_a)
\big(\ind{s\leftrightarrow A}-\Pp(s\leftrightarrow A)\big)\big]
\\
&\quad=
\sum_{r=1}^n\E[F(C_r)W_r]
-\E\bigg[F(C_a)\sum_{r=1}^n W_r\bigg]
=
\sum_{r=1}^n\E[(F(C_r)-F(C_a))W_r].
\end{aligned}
\]
The term $r=1$ vanishes as $C_1=C_a$ by our ordering choice.
To apply Proposition~\ref{prop:weighted}, we now need to express the difference $F(C_r)-F(C_a)$ as an increasing function of the single cluster $C_r$.
For $r\geq2$, $W_r$ vanishes if $a_r$ has been discovered in an earlier cluster. In particular, since $a=a_1$, this implies that $a\notin C_r$ on $W_r\neq 0$. Conditioned on $C_r=C$ with $a\notin C$, the cluster $C_a$ has the law of percolation with all edges incident to $C$ forced closed. This suggests defining
\[
H(C):=F(C)-\E_{\mathrm{Off} C}[F(C_a)], \quad \text{implying }\quad \E[(F(C_r)-F(C_{a}))\ W_r] = \E[H(C_r)\ W_r]
\]
for $r\ge 2$.
 The function $H$ is increasing: adding edges to $C$ increases $F(C)$; these edges are closed under $\Pp_{\Off C}$ and thus $\E_{\mathrm{Off} C}[F(C_a)]$ decreases. Proposition~\ref{prop:weighted} therefore proves \eqref{eq:fkg-stronger-proof} and hence the pre-FKG inequality in Theorem \ref{thm:strong}.
\end{proof}

\section{A stronger correlation inequality:
proof of Proposition~\ref{prop:weighted}}
\label{sec:prop2}

Throughout this section, we let $\gamma\in\mathbb R^n$
and write $W_r=W_r^\gamma$ when no confusion can arise.
We make no assumptions on $\gamma$ until the very end.
Since $W_r$ vanishes outside the event
\[
    D_r:=\{a_r\not\leftrightarrow A_{<r}\},
\]
we have $\E[F(C_r)\ W_r]
    =\Pp(D_r)\E[F(C_r)\ W_r\mid D_r]$.
It therefore suffices to analyse the contribution of
exploration step $r$ conditionally on discovering
a new cluster.

\medskip
\noindent\textbf{The last exploration step.\ }
On $D_r$, by definition of $W_r$ in \eqref{eq:wr},
$
    W_r=\ind{s\leftrightarrow a_r}
    -\sum_{j=r}^n\gamma_j\ind{a_j\leftrightarrow a_r}.$
For the last step,
we have $W_n=\ind{s\leftrightarrow a_n}-\gamma_n$ on $D_n$,
which is increasing in $C_n$, unlike $W_r$ in general.
Applying the BHK inequality~\cite{BHK} yields
\begin{equation}\label{eq:bhk-bound}
\begin{aligned}
    \E[F(C_n)\ W_n]=\E\Big[\mathbf{1}_{D_n}\E[F(C_n)\ W_n\mid D_n]\Big]
    &\ge \E[F(C_n)\mid D_n]\ \E[W_n].
    \end{aligned}
\end{equation}
For this lower bound to be nonnegative for every
increasing cluster function $F$, we need
$\E[W_n]=0$, or equivalently, $
    \gamma_n=\Pp(s\leftrightarrow a_n\mid D_n)$.
For now, we continue with arbitrary
$\gamma\in\mathbb R^n$.

\medskip
\noindent\textbf{A decomposition.\ }
To relate $\E[F(C_r)\ W_r\mid D_r]$ to expressions
involving later exploration steps, we exploit
\eqref{eq:total-fluctuation}, which allows us to
write
\begin{equation}\label{eq:wr-rearranged}
    W_r
    =
    1-\sum_{j=1}^n\gamma_j
    -\sum_{j<r}W_j
    -\sum_{j>r}W_j -\ind{s\not\leftrightarrow A}.
\end{equation}
This expression also involves
earlier increments, whereas our induction hypothesis
should only concern the later ones.
Since $(W_1,\ldots,W_{r-1})$ are determined by $C_{<r}$,
their contributions vanish if we multiply
\eqref{eq:wr-rearranged} by a random variable with
mean zero conditionally on $C_{<r}$ and $D_r$. We therefore introduce the conditionally centered
remainder
\[
    \Delta_r^F
    := F(C_r)-\E[F(C_r)\mid C_{<r},D_r].
\]
We interpret $\Delta_r^F$ as the fluctuation of the
cluster statistic $F(C_r)$ around its conditional
mean given the earlier exploration. 
By the Off method, on $D_r$ we have
$\E[F(C_r)\mid C_{<r},D_r]=\E_{\Off C_{<r}}[F(C_r)]$.
We thus decompose
\begin{equation}\label{eq:decompose-f}
    \E[F(C_r)\ W_r]\ \big/\ \Pp(D_r)=\E[F(C_r)\ W_r\mid D_r]
    =
    \E[\Delta_r^F W_r\mid D_r]
    +
    \E\big[\E_{\Off C_{<r}}[F(C_r)]\ W_r\mid D_r\big].
\end{equation}

\noindent\emph{The fluctuation term.\ }
Substituting \eqref{eq:wr-rearranged} into the
first term in \eqref{eq:decompose-f}, the constant term and $W_1,\ldots, W_{r-1}$ vanish since
$\E[\Delta_r^F\mid C_{<r},D_r]=0$ by definition of $\Delta_r^F$:
\begin{align}
    \E[\Delta_r^F W_r\mid D_r]
    &=
    \E\Big[
        \E[\Delta_r^F W_r\mid C_{<r},D_r]
        \,\Big|\, D_r
    \Big]\nonumber\\
    &=
    \sum_{j>r}\E[-\Delta_r^F W_j\mid D_r]+\E[-\Delta_r^F;s\not\leftrightarrow A\mid D_r]\label{eq:remaining-terms}.
\end{align}
To interpret the remaining terms and apply the induction hypothesis later, we would like to write $\Delta_r^F$ as a function of $C_j$ and $C_s$, respectively. We start with the summands in the sum. Suppose we have
revealed $C_{<r}$ and that $D_r$ holds.
Rather than revealing $C_r$ next, we first reveal a later
cluster $C_j$, thereby determining $W_j$.
Since $W_j$ vanishes outside $D_j$, the tower
property gives
\begin{align*}
    \E[-\Delta_r^F W_j\mid C_{<r},D_r]
    &=
    \E\Big[
        \E[-\Delta_r^F
            \mid C_{<r},D_r,C_j,D_j] \ W_j
        \,\Big|\, C_{<r},D_r
    \Big].
\end{align*}
The inner conditional expectation captures the effect of revealing $C_j$ on the conditional mean of $F(C_r)$. On $D_j$, the cluster $C_j$ is disjoint from $C_{<r}$ and $C_r$, so the Off method gives
\begin{align}
    \E[-\Delta_r^F\mid C_{<r},D_r,C_j,D_j]&=
    \E[F(C_r)\mid C_{<r},D_r]
    -
    \E[F(C_r)\mid C_{<r},D_r,C_j,D_j]\nonumber\\
    &=
    \E_{\Off C_{<r}}[F(C_r)]
    -
    \E_{\Off(C_{<r}\cup C_j)}[F(C_r)]
    \ge 0.\label{eq:nonnegativity}
\end{align}
Indeed, revealing a later, previously undiscovered cluster reduces the space available to $C_r$ and therefore decreases the conditional mean of $F(C_r)$ for increasing $F$. This shows that the minus sign arising from \eqref{eq:wr-rearranged} is favourable.

We now return to the original percolation
measure and condition on $C_j$:
\begin{align*}
    \Pp(D_r)\ \E[-\Delta_r^F W_j\mid D_r]
    =
    \E[-\Delta_r^F\mathbf{1}_{D_r} W_j]&=
    \E\Big[
        \E[-\Delta_r^F\mathbf{1}_{D_r}
            \mid C_j,D_j]\ W_j
    \Big]\\&=
    \E\Big[
        \underbrace{\E_{\Off C_j}[-\Delta_r^F\mathbf{1}_{D_r}]}_{\textstyle=:\Phi_r^F(C_j)}\ W_j
    \Big],
\end{align*}
where the last equality follows from the Off method as $C_j$ does not contain any vertex in $A_{<r}\subseteq A_{<j}$ on $W_j\neq 0$, so when $D_j$ holds. 
By the same conditioning argument as in
\eqref{eq:nonnegativity}, we can write
\begin{equation}\label{eq:phi-prediction}
    \Phi_r^F(C)
    =
    \E_{\Off C}\Big[
        \mathbf{1}_{D_r}
        \Big(
            \E_{\Off C_{<r}}[F(C_r)]
            -
            \E_{\Off(C_{<r}\cup C)}[F(C_r)]
        \Big)
    \Big],
\end{equation}
In particular, $\Phi_r^F(C)\geq0$ for increasing $F$ by \eqref{eq:nonnegativity}. Thus, $\Phi_r^F(C)$ captures the decrease in the conditional mean of $F(C_r)$ due to revealing $C$ first, averaged over the earlier cluster union away from $C$ and accounting for the event $D_r$.

The term in \eqref{eq:remaining-terms} involving $\ind{s\not\leftrightarrow A}$
can be treated analogously.
Consequently, multiplying
\eqref{eq:remaining-terms} by $\Pp(D_r)$,
we obtain
\begin{equation}\label{eq:remainder-decomposed}
    \E[\Delta_r^F W_r]
    =
    \E[\Phi_r^F(C_s);s\not\leftrightarrow A]
    +
    \sum_{j>r}\E[\Phi_r^F(C_j)\ W_j].
\end{equation}

\medskip
\noindent\emph{The averaging term.\ }
The conditional centering has allowed us to
eliminate the earlier increments, at the expense
of introducing the second term in
\eqref{eq:decompose-f}, which is an averaged version of $F(C_r)$ conditional on $C_{<r}$. Similar to below \eqref{eq:remaining-terms}, we would like to write this conditional expectation as a function of $C_r$. This yields a form similar to our original expression $\E[F(C_r)\ W_r]$.
Since $W_r$ is determined by $C_r$, we can
condition on $C_r$ and only then reveal the earlier cluster union $C_{<r}$:
\begin{align}
    \E\big[
        \E_{\Off C_{<r}}[F(C_r)]\ W_r
        \,\big|\, D_r
    \big]
    &=
    \E\bigg[
        \E\Big[
            \E_{\Off C_{<r}}[F(C_r)]
            \,\Big|\, C_r,D_r
        \Big]W_r
        \,\bigg|\, D_r
    \bigg]\nonumber\\
    &=
    \E\bigg[
        \underbrace{
        \E_{\Off C_r}\Big[
            \E_{\Off C_{<r}}[F(C_r)]
        \Big]
        }_{\textstyle=:(\mathcal G_r F)(C_r)}
        W_r
        \,\bigg|\, D_r
    \bigg].\label{eq:averaging-term}
\end{align}
In the last equality, we used the Off method:
on $D_r$, the earlier cluster union is disjoint
from $C_r$, so that conditionally on $C_r=C$,
we can sample $C_{<r}$ by forcing all edges
incident to $C$ closed.

We interpret $\mathcal G_r$ as the transition
operator of a Markov chain on possible clusters
of $a_r$ introduced by van den Berg,
H\"aggstr\"om and Kahn~\cite{BHK};
see also~\cite{Haggstrom}.
Starting from $C_r=C$ disjoint from $A_{<r}$, one step first samples
the earlier cluster union $C_{<r}$ under
$\Pp_{\Off C}$, and then samples a new cluster
of $a_r$ under $\Pp_{\Off C_{<r}}$.
These are successive conditional resamplings
under the law given $D_r$.

\medskip
\noindent\textbf{A recursive expression.\ }
Multiplying \eqref{eq:decompose-f} and
\eqref{eq:averaging-term} by $\Pp(D_r)$,
and using \eqref{eq:remainder-decomposed}, we obtain
for arbitrary $\gamma\in\mathbb R^n$, and any cluster function $F$,
\begin{equation}\label{eq:base-case}
    \E[F(C_r)\ W_r^\gamma]
    =
    \E[(\mathcal G_r F)(C_r)\ W_r^\gamma]
    +
    \E[\Phi_r^F(C_s);s\not\leftrightarrow A]
    +
    \sum_{j>r}\E[\Phi_r^F(C_j)\ W_j^\gamma].\tag{$\star$}
\end{equation}
Neither $\mathcal G_r$ nor $\Phi_r^F$ depends
on our choice of weights.
For increasing $F$, the second term on the
right-hand side of \eqref{eq:base-case} is
nonnegative by \eqref{eq:phi-prediction}.
To control the sum, suppose that
\begin{equation}\label{eq:induction-hyp}
    \E[H(C_j)\ W_j^\gamma]\ge 0
    \qquad\text{for all }j>r\text{ and  for every
increasing cluster function $H$}.
    \tag{Hyp}
\end{equation}
If in addition $\Phi_r^F$ is increasing, the sum is
nonnegative, and thus $
    \E[F(C_r)\ W_r^\gamma]
    \ge
    \E[(\mathcal G_r F)(C_r)\ W_r^\gamma]$.
If, moreover, $\mathcal G_r$ preserves monotonicity,
we can iterate this inequality, gradually averaging
out the fluctuations of $F$ without increasing
the expression of interest.
Convergence of $\mathcal G_r^m F$ to a constant
would then yield a lower bound involving only
the mean of $W_r^\gamma$, as in
\eqref{eq:bhk-bound}.

The following two lemmas establish the required
properties of $\Phi_r^F$ and $\mathcal G_r$. We prove them in Section~\ref{sec:off}; they are also given in
\cite[Lemmas 6--7]{Gouere} and
\cite[Lemmas 9, 11]{BlancRenaudie}.
\begin{lemma}
\label{lem:decomposition}
For every increasing cluster function $F$,
the function $\Phi_r^F$ from
\eqref{eq:remainder-decomposed} is increasing.
\end{lemma}

\begin{lemma}
\label{lem:averaging}
The operator $\mathcal G_r$ preserves monotonicity.
Moreover, for every function $F$ of clusters
and every possible cluster $C$ containing $a_r$
and disjoint from $A_{<r}$,
\begin{equation}\label{eq:mixing}
    \lim_{m\to\infty}(\mathcal G_r^m F)(C)
    =
    \E[F(C_r)\mid D_r].
\end{equation}
\end{lemma}

\begin{proof}[Proof of Proposition~\ref{prop:weighted}
subject to Lemmas~\ref{lem:decomposition}
and~\ref{lem:averaging}]
Under \eqref{eq:induction-hyp}, nonnegativity of $\Phi_r^F$,
Lemma~\ref{lem:decomposition}, and
\eqref{eq:base-case} yield $
    \E[F(C_r)\ W_r^\gamma]
    \ge
    \E[(\mathcal G_r F)(C_r)\ W_r^\gamma]$.
Since $\mathcal G_r$ preserves monotonicity by
Lemma~\ref{lem:averaging}, we can iterate this
inequality to obtain
\[
    \E[F(C_r)\ W_r^\gamma]
    \ge
    \lim_{m\to\infty}
    \E[(\mathcal G_r^m F)(C_r)\ W_r^\gamma].
\]
By Lemma \ref{lem:averaging}, $(\mathcal G_r^m F)(C)$
converges to the constant $\E[F(C_r)\mid D_r]$
for every possible cluster $C$ containing $a_r$
and disjoint from $A_{<r}$ (uniformly, as the
state space is finite).
Since $W_r^\gamma$ vanishes outside $D_r$,
this yields
\begin{equation}\label{eq:averaging-lower-bound}
    \E[F(C_r)\ W_r^\gamma]
    \ge
    \E\Big[\lim_{m\to\infty}(\mathcal G_r^m F)(C_r)\ W_r^\gamma\Big]
    =
    \E[F(C_r)\mid D_r]\ \E[W_r^\gamma].    \tag{$\star\star$}
\end{equation}
This recovers the lower bound
\eqref{eq:bhk-bound} for an arbitrary exploration
step under \eqref{eq:induction-hyp}.

\pagebreak[3]
\medskip
\noindent\textbf{Choosing the weights by backward recursion.\ }
Recall that $W_r^\gamma$ depends only on
$\gamma_r,\ldots,\gamma_n$.
We can therefore choose the weights successively,
starting from $\gamma_n$, without affecting the
inequalities already established for later
exploration steps.

For $r=n$, the induction hypothesis \eqref{eq:induction-hyp} is vacuous.
By \eqref{eq:averaging-lower-bound}, choosing
$\gamma_n^\ast=\Pp(s\leftrightarrow a_n\mid D_n)$
ensures that $\E[F(C_n)\ W_n^\gamma]\geq0$
for increasing cluster functions $F$,
recovering our proposed choice below~\eqref{eq:bhk-bound}. 
Now suppose that we have chosen
$\gamma_{r+1}^\ast,\ldots,\gamma_n^\ast$
such that \eqref{eq:induction-hyp} holds.
By \eqref{eq:averaging-lower-bound}, it suffices
to choose $\gamma_r$ such that
$\E[W_r^\gamma]=0$.
By \eqref{eq:wr}, this uniquely determines
\begin{equation}\label{eq:gamma-formula}
    \gamma_r^\ast
    =
    \Pp(s\leftrightarrow a_r\mid D_r)
    -
    \sum_{j>r}\gamma_j^\ast
    \Pp(a_j\leftrightarrow a_r\mid D_r).
\end{equation}
Proceeding backwards, we thus construct
$\gamma^\ast$ satisfying the clusterwise correlation
inequalities at every exploration step.
It is the unique solution to
$
    (\E[W_r^{\gamma^\ast}])_{r\in[n]}=0$.
\end{proof}

\subsection{The Off method: proofs of
Lemmas~\ref{lem:decomposition} and~\ref{lem:averaging}}
\label{sec:off}

We prove the remaining lemmas for
completeness; see also
\cite[Lemmas 6--7]{Gouere} and
\cite[Lemmas 9, 11]{BlancRenaudie}.

\begin{proof}[Proof of Lemma~\ref{lem:decomposition}]
To compare $\Phi_r^F(C)$ and $\Phi_r^F(C')$ for
$C\subseteq C'$, we realize the two terms in
\eqref{eq:phi-prediction} on a single percolation
configuration.

Let $\omega$ be sampled from the product measure
$\Pp$, and write $\omega\Off C$ for the configuration
obtained by closing all edges incident to $C$.
We explore the earlier cluster union
$B=C_{<r}(\omega\Off C)$.
This exploration inspects the edge states in
$\omega\Off C$ of edges incident to $B$.
The original states of all edges with no endpoint
in $B$ remain unrevealed and independent with
their original parameters.
In particular, edges incident to $C$ that do not
touch $B$ retain their original states, even though
they were artificially closed in the first
configuration.

Using these unrevealed edge states to sample under
$\Pp_{\Off B}$, we obtain from \eqref{eq:phi-prediction}
\begin{equation}\label{eq:coupling}
    \Phi_r^F(C)
    =
    \E\Big[
        \mathbf{1}_{\{a_r\notin B\}}
        \Big(
            F\big(C_r(\omega\Off B)\big)
            -
            F\big(C_r(\omega\Off C)\big)
        \Big)
    \Big].
\end{equation}
On $\{a_r\notin B\}$, the difference is
nonnegative: any open path from $a_r$ in
$\omega\Off C$ avoids $B$ and thus remains open
in $\omega\Off B$.
Now fix $\omega$, let $C\subseteq C'$, and set
$B'=C_{<r}(\omega\Off C')$.
Closing more edges shrinks both clusters:
\[
    B'\subseteq B,
    \qquad
    C_r(\omega\Off C')
    \subseteq C_r(\omega\Off C).
\]
The first inclusion implies that
    $C_r(\omega\Off B)
    \subseteq C_r(\omega\Off B')$.
Thus, as $C$ increases, the indicator and the
first $F$-term in \eqref{eq:coupling} both increase,
while the second $F$-term decreases.
Since the difference of the two $F$-terms is
nonnegative whenever the indicator equals one,
the entire integrand is increasing in $C$.
Taking expectations proves the claim.
\end{proof}

\begin{proof}[Proof of Lemma~\ref{lem:averaging}]
\emph{Monotonicity.\ }
Recall from \eqref{eq:averaging-term} that
\[
    (\mathcal G_r F)(C)
    =
    \E_{\Off C}\Big[
        \E_{\Off C_{<r}}[F(C_r)]
    \Big].
\]
To see that $\mathcal G_r$ preserves monotonicity,
let $C\subseteq C'$ and couple the two resamplings
using the same percolation configurations.
Closing more edges around $C'$ shrinks the earlier
cluster union $C_{<r}$, which in turn leaves more
edges available for the resampled cluster $C_r$.
Thus, the final cluster obtained from $C'$
contains the one obtained from $C$, and
$(\mathcal G_r F)(C)\le(\mathcal G_r F)(C')$
for increasing $F$.

\medskip
\noindent\emph{Convergence.\ }
The two steps defining $\mathcal G_r$ are
successive conditional resamplings under $D_r$,
so the law of $C_r$ given $D_r$ is stationary.
The chain is irreducible, since every possible
cluster can reach $\{a_r\}$ and conversely,
both with positive probability.
Indeed, the earlier cluster union can equal
$A_{<r}$ with positive probability, from which
any admissible cluster of $a_r$ can be sampled
with positive probability.
The chain is also aperiodic, since it can remain
at $\{a_r\}$ in one step.
These properties follow from $p_e\in(0,1)$
and the finiteness of the graph.
Hence the chain converges to its stationary
distribution, proving \eqref{eq:mixing}.
\end{proof}

\section{Characterization of the admissible weights for post-FKG}
\label{sec:characterization}

In this section we characterize the set of weights
$\gamma$ satisfying the conditions in
\eqref{eq:gamma-conditions1}, or equivalently~\eqref{eq:gamma-conditions}.
We call such weights \emph{admissible} and denote
their set by
\begin{equation}\label{eq:admissible-set}
    \mathcal K
    :=
    \bigg\{
        \gamma\in\mathbb R_{\geq0}^A:
        \E[F(C_s);s\leftrightarrow A]
        \geq
        \sum_{a\in A}\gamma_a\E[F(C_a)]
        \text{ for all increasing }F
    \bigg\}.
\end{equation}
The set $\mathcal K$ is compact and convex, and
every element satisfies
$\sum_{a\in A}\gamma_a=\Pp(s\leftrightarrow A)$
by considering the functions $F\equiv\pm1$.
We write $\operatorname{conv}(X)$ for the convex
hull of a set $X\subseteq\mathbb R^A$. For each ordering $\pi$ of $A$, write
$\gamma^\pi=(\gamma_a^\pi:a\in A)$ for the
weight vector obtained in Proposition~\ref{prop:weighted},
indexed by the vertices of $A$ rather than their
positions in the ordering.

\begin{proposition}[Characterization of admissible weights]
\label{prop:admissible}
The extreme points of $\mathcal K$ are precisely
these vectors $\gamma^\pi$. Moreover,
\begin{align*}
    \mathcal K
    &=
    \operatorname{conv}
    \big(\{\gamma^\pi:\pi\text{ an ordering of }A\}\big)\\
    &=
    \left\{
        \gamma\in\mathbb R^A:
        \quad
        \sum_{a\in A}\gamma_a=\Pp(s\leftrightarrow A),
        \quad
        \sum_{a\in A}\gamma_a\Pp(a\leftrightarrow B)
        \leq\Pp(s\leftrightarrow B)
        \quad\text{for all }B\subseteq A
    \right\}.
\end{align*}
\end{proposition}

Thus, even though the extreme points are defined
via orderings of $A$, the set of admissible weights
admits an order-independent characterization.
In particular, to establish admissibility of a
normalized weight vector, it suffices to test
the condition in \eqref{eq:admissible-set} against
connection events to subsets of $A$.

Proposition~\ref{prop:weighted} and
Lemma~\ref{cor:nonneg} establish that
$\gamma^\pi\in\mathcal K$ for every ordering $\pi$
of $A$. By convexity,
\[
    \operatorname{conv}
    \big(\{\gamma^\pi:\pi\text{ an ordering of }A\}\big)
    \subseteq\mathcal K.
\]
Moreover, choosing $F(C)=\ind{C\cap B\neq\varnothing}$
in \eqref{eq:admissible-set}, we see that every
$\gamma\in\mathcal K$ satisfies
\begin{equation}\label{eq:connection-constraints}
    \sum_{a\in A}\gamma_a\Pp(a\leftrightarrow B)
    \leq\Pp(s\leftrightarrow B),
    \qquad B\subseteq A.
\end{equation}
We will show that any normalized weight vector
satisfying these connection inequalities belongs
to the convex hull of the vectors $\gamma^\pi$,
thereby establishing both characterizations of
$\mathcal K$ in Proposition~\ref{prop:admissible}.

\medskip
\noindent\textbf{Saturation of connection inequalities.\ }
For an ordering $\pi=(a_1,\ldots,a_n)$ of $A$,
write $A_{\leq r}^\pi=\{a_1,\ldots,a_r\}$.
Recall the exploration process $W^\gamma$
associated with this ordering, where $\gamma_j$
denotes the weight assigned to $a_j$.
Stopping the exploration after step $r$, we have
discovered precisely the clusters intersecting
$A_{\leq r}^\pi$. Arguing as for
\eqref{eq:total-fluctuation}, we obtain
\begin{equation}\label{eq:partial-fluctuation}
    \sum_{j=1}^r W_j^\gamma
    =
    \ind{s\leftrightarrow A_{\leq r}^\pi}
    -
    \sum_{a\in A}\gamma_a
    \ind{a\leftrightarrow A_{\leq r}^\pi}.
\end{equation}
For the weights $\gamma^\pi$, each increment
has mean zero. Taking expectations yields
\begin{equation}\label{eq:prefix-saturation}
    \sum_{a\in A}\gamma_a^\pi
    \Pp(a\leftrightarrow A_{\leq r}^\pi)
    =
    \Pp(s\leftrightarrow A_{\leq r}^\pi),
    \qquad r\in[n].
\end{equation}
Conversely, subtracting consecutive equalities
in \eqref{eq:prefix-saturation} recovers the
centering equations, which uniquely determine
$\gamma^\pi$ by \eqref{eq:gamma-formula}.
Thus, $\gamma^\pi$  maximizes
the linear functionals
\[
    \gamma\longmapsto
    \sum_{a\in A}\gamma_a
    \Pp(a\leftrightarrow A_{\leq r}^\pi),
    \qquad \text{ for all $r\in[n]$ simultaneously,}
\]
over all normalized weights satisfying
\eqref{eq:connection-constraints}.
To establish the convex hull characterization,
we aim to show that every linear functional
$\gamma\mapsto\sum_{a\in A}\gamma_a h(a)$,
for $h:A\to\mathbb R$, is maximized by one of
the vectors $\gamma^\pi$.
In view of \eqref{eq:prefix-saturation}, it
suffices to decompose $h$ into a nonnegative
linear combination of connection probabilities
to prefixes of a suitably chosen ordering,
up to an additive constant.

\begin{lemma}[Decomposition of functions on $A$]
\label{lem:function-decomposition}
For every function $h:A\to\mathbb R$, there exists
an ordering $\pi$ of $A$ and coefficients
$\lambda_1,\ldots,\lambda_n\in\mathbb R$, with
$\lambda_r\geq0$ for $r<n$, such that
\begin{equation}\label{eq:h-decomposition}
    h(a)
    =
    \sum_{r=1}^n\lambda_r
    \Pp(a\leftrightarrow A_{\leq r}^\pi),
    \qquad a\in A.
\end{equation}
\end{lemma}
\begin{proof}
We construct the ordering and the coefficients
successively. Choose $a_1$ maximizing $h$ and
set $h_1=h$. Suppose that we have chosen
$a_1,\ldots,a_r$ and obtained a function $h_r$
attaining its maximum at every vertex in
$A_{\leq r}^\pi$.

Since $\Pp(a\leftrightarrow A_{\leq r}^\pi)$
equals one on $A_{\leq r}^\pi$ and is strictly
smaller than one outside it, subtracting a
nonnegative multiple of this function from $h_r$
decreases the values on $A_{\leq r}^\pi$ faster
than those outside it.
We subtract just enough for an additional
vertex to attain the maximum. More precisely,
we set
\begin{equation}\label{eq:lambda}
    \lambda_r
    :=
    \min_{a\in A\setminus A_{\leq r}^\pi}
    \frac{h_r(a_1)-h_r(a)}
         {\Pp(a\not\leftrightarrow A_{\leq r}^\pi)}
    \geq0,
\end{equation}
and define
\[
    h_{r+1}(a)
    :=
    h_r(a)-\lambda_r
    \Pp(a\leftrightarrow A_{\leq r}^\pi).
\]
The denominator in \eqref{eq:lambda} is
strictly positive, since all edges incident
to $a$ are closed with positive probability.
By our choice of $\lambda_r$, we have for
every $a\in A$,
\[
    h_{r+1}(a_1)-h_{r+1}(a)
    =
    h_r(a_1)-h_r(a)
    -
    \lambda_r\Pp(a\not\leftrightarrow A_{\leq r}^\pi)
    \geq0,
\]
with equality for every $a\in A_{\leq r}^\pi$
and for any minimizer in \eqref{eq:lambda}.
Choosing such a minimizer as $a_{r+1}$,
we see that $h_{r+1}$ attains its maximum at
every vertex in $A_{\leq r+1}^\pi$.

Proceeding in this way, $h_n$ is constant on $A$. Denoting this constant by $\lambda_n$ and using
that $\Pp(a\leftrightarrow A)=1$ for every $a\in A$,
we obtain
\[
    h(a)=h_1(a)
    = h_n(a)+\sum_{r=1}^{n-1}(h_r(a)-h_{r+1}(a))
    = \sum_{r=1}^n\lambda_r
    \Pp(a\leftrightarrow A_{\leq r}^\pi). \qedhere
\]
\end{proof}

\begin{proof}[Proof of Proposition~\ref{prop:admissible}]
Let $\gamma\in\mathbb R^A$ satisfy
$\sum_{a\in A}\gamma_a=\Pp(s\leftrightarrow A)$
and the connection inequalities
\eqref{eq:connection-constraints}.
Fix an arbitrary function $h:A\to\mathbb R$,
and choose an ordering $\pi$ and
coefficients as in Lemma~\ref{lem:function-decomposition}.
Using \eqref{eq:h-decomposition},
\eqref{eq:connection-constraints}, and
\eqref{eq:prefix-saturation}, we obtain
\begin{align*}
    \sum_{a\in A}\gamma_a h(a)
    &=
    \sum_{r=1}^n\lambda_r
    \sum_{a\in A}\gamma_a
    \Pp(a\leftrightarrow A_{\leq r}^\pi)\\
    &\leq
    \sum_{r=1}^n\lambda_r
    \Pp(s\leftrightarrow A_{\leq r}^\pi)\\
    &=
    \sum_{r=1}^n\lambda_r
    \sum_{a\in A}\gamma_a^\pi
    \Pp(a\leftrightarrow A_{\leq r}^\pi)
    =
    \sum_{a\in A}\gamma_a^\pi h(a).
\end{align*}
The inequality follows from $\lambda_r\geq0$ for
$r<n$ and the normalization constraint $\sum_a\gamma_a=\Pp(s\leftrightarrow A)$ for $r=n$.
If $\gamma$ did not belong to the convex hull of
the vectors $\gamma^\pi$, the separating hyperplane
theorem would yield a function $h:A\to\mathbb R$
such that
\[
    \sum_{a\in A}\gamma_a h(a)
    >
    \sum_{a\in A}\gamma_a^\pi h(a)
    \qquad\text{for every ordering }\pi,
\]
contradicting the above inequality.
Thus, every normalized weight vector satisfying
\eqref{eq:connection-constraints} belongs to the
convex hull of the vectors $\gamma^\pi$, proving
both characterizations of $\mathcal K$.

Finally, each $\gamma^\pi$ is an extreme point
of $\mathcal K$: if it were a convex combination
of other admissible weight vectors, each of these
vectors would also have to saturate all the
connection inequalities in~\eqref{eq:prefix-saturation}.
But these equalities uniquely determine
$\gamma^\pi$.
Conversely, every extreme point of $\mathcal K$
must be one of the vectors $\gamma^\pi$, since
$\mathcal K$ is their convex hull.
\end{proof}

 \section{Extension to the random-cluster model}\label{sec:FK}

The exploration argument also proves the pre-FKG inequality for the random-cluster model with $q\geq 1$ and free boundary conditions, established in~\cite{JiangLangSun}. Indeed, neither the construction of the exploration process nor the decomposition into the averaging and fluctuation terms relies on independence.
We now let $\Pp_{\Off C}$ denote the random-cluster measure with all edges incident to $C$ forced closed.
By the spatial Markov property, the conditional expectation identities involving the Off measure remain valid. Moreover, stochastic domination gives
\[
C\subseteq C'
\quad\Longrightarrow\quad
\Pp_{\Off C'}\preceq_{\mathrm{st}}\Pp_{\Off C}.
\]
This suffices to establish the monotonicity of $H$ in the
proof of Theorem~\ref{thm:strong} and of the averaging operator
$\mathcal G_r$ in Lemma~\ref{lem:averaging}.
The proof of convergence of the latter is unchanged.

The only substantial modification concerns
Lemma~\ref{lem:decomposition}: the coupling used in its proof
relies on independence. However, the nonnegativity and
monotonicity of $\Phi_r^F$ in the random-cluster setting
are precisely the deletion monotonicity result of
\cite[Lemma~1]{JiangLangSun}, applied with $U=A_{<r}$
and $b=a_r$. The remainder of the proof carries over unchanged.

\pagebreak[3]
\medskip
\noindent\textbf{Acknowledgements and use of AI.\ } We thank Žarko Bulić, Ruairi Garrett, Ike Glassbrook,  and Zhiqi Zhao for their talks and helpful comments on earlier drafts, as well as all participants for the many lively discussions and laughs in the reading group that led to this note. The reading group thanks Arthur Blanc-Renaudie and Jean-Baptiste Gou\'er\'e for diving into AI-generated work which helped us to gain deeper understanding, and the author thanks them for reading an early draft. We used AI tools to obtain a deeper understanding of the proofs in~\cite{BlancRenaudie,Gouere}, to polish and iterate on our write-up, to find the short deduction of Theorem~\ref{thm:strong} from Proposition~\ref{prop:weighted}, and to characterize the weights in Section \ref{sec:characterization}.

\end{document}